\documentclass[a4paper, 12pt]{amsart}

\usepackage[T1]{fontenc}
\usepackage[utf8]{inputenc}

\usepackage{amssymb}
\usepackage{mathrsfs}
\usepackage{mathtools}
\usepackage{enumitem}
\usepackage{stmaryrd}
\usepackage{hyperref}
\hypersetup{hidelinks}
\usepackage{microtype}
\usepackage{xparse}
\usepackage{cite}
\usepackage{scalerel}
\usepackage{graphicx}
\usepackage{tikz}
\usepackage{xcolor}

\allowdisplaybreaks[2]

\newtheorem{theorem}{Theorem}[section]
\newtheorem{proposition}[theorem]{Proposition}
\newtheorem{lemma}[theorem]{Lemma}

\theoremstyle{definition}

\numberwithin{equation}{section}

\theoremstyle{plain}
\newtheorem*{conjecture}{Conjecture}

\newcommand{\N}{\mathbb N}

\newcommand{\Z}{\mathbb Z}
\newcommand{\C}{\mathbb C}

\DeclareMathOperator{\diag}{diag}
\DeclareMathOperator{\tr}{tr}

\ExplSyntaxOn
\NewDocumentCommand{\cycle}{ O{\;} m }
{
	(
	\alec_cycle:nn { #1 } { #2 }
	)
}

\seq_new:N \l_alec_cycle_seq
\cs_new_protected:Npn \alec_cycle:nn #1 #2
{
	\seq_set_split:Nnn \l_alec_cycle_seq { , } { #2 }
	\seq_use:Nn \l_alec_cycle_seq { #1 }
}
\ExplSyntaxOff

\title{Asymptotic L'vov-Kaplansky conjecture}

\author{Daniel Vitas}
\address{Department of Mathematics, Faculty of Mathematics and Physics,  University of Ljubljana, Slovenia \newline \indent 
Institute of Mathematics, Physics and Mechanics, Ljubljana, Slovenia}

\email{daniel.vitas@imfm.si}

\thanks{\emph{Mathematics Subject Classification} (2020). Primary 16R10; Secondary 16S50.}
\keywords{Multilinear polynomial, matrix algebra, L'vov--Kaplansky conjecture, roots of unity}

\begin{document}

\begin{abstract}
	For every $d \in \N$ there is an integer $N_d$ such that for every nonzero multilinear polynomial $f$ of degree $d$, its image $f(M_{n}(\C))$ is a vector space for every $n \geq N_d$.
\end{abstract}

\maketitle

\section{Introduction}

Let $d \in \N$ and let $\C\langle x_1, \ldots, x_d \rangle$ be the free associative unital algebra over $\C$ in $d$ variables; we call its elements \emph{noncommutative polynomials}. For $n\in\N$ and $f\in\C\langle x_1,\ldots,x_d\rangle$, we call the set
\[ f(M_n(\C)) = \{f(X_1,\ldots,X_d) \mid X_1, \ldots, X_d \in M_n(\C)\}\]
the \emph{image of $f$ in $M_n(\C)$}.

Images of noncommutative polynomials in $M_n(\C)$ have been
extensively studied; see the survey \cite{KMRY} and, for
related Waring-type problems, \cite[Section~4]{BM26}.

A noncommutative polynomial $f \in \C\langle x_1,\ldots,x_d\rangle$ is called \emph{multilinear (of degree $d$)} if
\begin{equation}\label{eq-multilinear}
f = \sum_{\sigma \in S_d} \lambda_{\sigma} x_{\sigma(1)} \cdots x_{\sigma(d)}
\end{equation}
for scalars $\lambda_{\sigma} \in \C$.

In \cite[Question~1.98]{Dniester} L'vov formulated the following conjecture, which is also attributed to Kaplansky \cite[Introduction]{KMR2}.

\begin{conjecture}[L'vov-Kaplansky conjecture]
	The image of a multilinear polynomial $f \in \C\langle x_1, \ldots, x_d \rangle$ in the algebra $M_n(\C)$ is one of the following four vector spaces:
	\begin{enumerate}[label=\roman*)]
		\item the zero space $\{0\}$,
		\item the space of all scalar matrices $\C I_n$,
		\item the space of all trace zero matrices $\mathrm{sl}_n(\C)$,
		\item or the whole algebra $M_n(\C)$.
	\end{enumerate}
\end{conjecture}

Equivalently, the conjecture asserts that the image $f(M_n(\C))$ is a vector space, since the linear span of the image of a noncommutative polynomial is always one of these four spaces \cite[Theorem~4.5]{BK09}.

Kanel-Belov, Malev and Rowen proved the conjecture for $2\times2$ matrices \cite{KMR2} and subsequently obtained partial results for $3\times3$ matrices \cite{KMR3}. For multilinear polynomials of degree three, Dykema and Klep proved the conjecture when $n$ is even or $n<17$ \cite{DK}; the author later proved it for every $n$ \cite{Vitas3}. The conjecture remains open in general for $n\geq3$ and $d\geq4$.

We say that $f$ is a \emph{sum of commutators} if
\[ f = \sum_i (g_i h_i - h_i g_i)\]
for finitely many $g_i, h_i \in \C \langle x_1,\ldots,x_d \rangle$; for a multilinear polynomial given by \eqref{eq-multilinear}, this is equivalent to
\[ \sum_{i=1}^{d} \lambda_{\sigma \circ (1 \, \cdots \, d)^{i}} = 0\]
for every $\sigma \in S_d$. Every sum of commutators takes trace zero values on matrices.

In this paper we will prove that the L'vov-Kaplansky conjecture is true asymptotically.

\begin{theorem} \label{main-thm}
	For every $d \in \N$ there is an integer $N_d$ such that for every nonzero multilinear polynomial $f$ of degree $d$, we have
	\[ f(M_n(\C)) = \begin{cases} \mathrm{sl}_n(\C), & \text{$f$ is a sum of commutators} \\ M_n(\C), & \text{otherwise} \end{cases}\]
	for every $n \geq N_d$.
\end{theorem}

For fixed degree $d$ and sufficiently large $n$, the sets $\{0\}$ and $\C I_n$ cannot be images of polynomials of degree $d$, since nonzero polynomial identities and nonconstant central polynomials of $M_n(\C)$ have degree at least $2n$ \cite[Theorem~2.3 and Corollary~2.4]{FMS22}.

The next section proves this theorem using two propositions established in the subsequent sections.

\section{Proof outline}

We now explain the main idea of the proof.
For a multilinear polynomial $f$ of degree $d$, set
\[ f_d = \sum_{\substack{\sigma \in S_d\\ \sigma(d)=d}} \lambda_{\sigma} x_{\sigma(1)} \cdots x_{\sigma(d-1)}. \]
We will say that $A \in M_n(\C)$ is in the \emph{regular image of $f$} if there are matrices $X_{1}, \ldots, X_{d} \in M_n(\C)$ such that
\[ A = f(X_{1}, \ldots, X_{d}) \quad \text{and} \quad f_d(X_{1},\ldots,X_{d-1}) \in \mathrm{GL}_{n}(\C).\]
The advantage of this condition is that a block matrix lies in the image of $f$ whenever its diagonal blocks lie in the regular image of $f$.

\begin{proposition} \label{reg-sur-ind}
	Let $f$ be a multilinear polynomial of degree $d$, and let $B = (B_{ij}) \in M_n(\C)$ be a block matrix where $B_{ij}$ are matrices of sizes $n_i \times n_j$. If for each $i $ there are matrices $X_{ij} \in M_{n_i}(\C)$ with
	\[B_{ii} = f(X_{i1},\ldots, X_{id})  \quad \text{and} \quad f_d(X_{i1},\ldots, X_{i,d-1}) \in \mathrm{GL}_{n_i}(\C),\]
	then $B$ is in the image of $f$.
\end{proposition}

\begin{proof}
	Let $r$ be the number of diagonal blocks. For $t_1, \ldots, t_r \in \C$ set
	\[Y_i(t_1,\ldots,t_r)=\diag(t_1X_{1i},\ldots,t_rX_{ri})\qquad(1\leq i<d).\]
	Let $Z = (Z_{ij})$ be a matrix in the same block form. Since $f$ is multilinear and the first $d-1$ entries are block diagonal, the $(i,j)$-th block of the matrix
	\begin{equation} \label{eq-poly-f} f(Y_1(t_1,\ldots,t_r), \ldots, Y_{d-1}(t_1,\ldots,t_r), Z) \end{equation}
	depends linearly on $Z_{ij}$ and involves only $t_i$ and $t_j$; denote this block by
	\[\phi_{ij}(t_i, t_j)(Z_{ij}).\]
	The coefficients of the linear map
	\[\phi_{ij}(t_i, t_j) \colon \C^{n_i \times n_j} \rightarrow \C^{n_i \times n_j}\]
	with respect to a fixed basis of $\C^{n_i \times n_j}$ are polynomials in $t_i$ and $t_j$.
	If $i \neq j$, we have
	\[ \phi_{ij}(1,0)(Z_{ij}) = f_d(X_{i1}, \ldots, X_{i,d-1}) Z_{ij}.\]
	This map is invertible because $f_d(X_{i1},\ldots,X_{i,d-1})$ is invertible. Thus each determinant $\det\phi_{ij}(t_i,t_j)$, for $i\neq j$, is a nonzero polynomial. Their product with $t_1\cdots t_r$ is also nonzero, so we can choose $t_1,\ldots,t_r\in\C\setminus\{0\}$ such that all the maps $\phi_{ij}(t_i,t_j)$ with $i\neq j$ are invertible.
	For $i \neq j$, choose $Z_{ij}$ such that
	\[\phi_{ij}(t_i, t_j)(Z_{ij}) = B_{ij},\]
	and set $Z_{ii} = t_i^{1-d} X_{id}$.
	With this choice the expression \eqref{eq-poly-f} becomes $B$, which shows that $B$ is in the image of $f$.
\end{proof}

The proof of the asymptotic L'vov-Kaplansky theorem therefore splits into two parts.
\begin{enumerate}[label=(\alph*)]
	\item\label{idea-1} Show that any matrix $A \in M_n(\C)$ (with $\tr A=0$ if $f$ is a sum of commutators) for sufficiently large $n$ is similar to a block matrix $(B_{ij})$ where blocks are of some specific sizes $n_i \times n_j$ and matrices $B_{ii}$ are contained in a certain small set $D_{n_i}$.
	\item\label{idea-2} Only for these specific sizes $n_i$, show that these small sets $D_{n_i}$ are contained in the regular image of $f$.
\end{enumerate}
The small set $D_{n_i}$ in our case will be the set of all diagonal matrices (with trace zero when $f$ is a sum of commutators). The following proposition, which we will prove in Section~\ref{sec-similarity}, shows \ref{idea-1}.

\begin{proposition} \label{sim-prop}
	For any two coprime positive integers $a$ and $b$, and any $n \geq ab$, every matrix $A \in M_n(\C)$ is similar to a block matrix $B = (B_{ij})$ where $B_{ij}$ are matrices of sizes $n_i \times n_j$ with $n_k \in \{a,b\}$ for every $k$, and $B_{ii}$ are diagonal matrices. Furthermore, if $A$ has trace zero, then $B_{ii}$ can be chosen to also have trace zero.
\end{proposition}

We will choose $a=p^2$ and $b=q^2$ for two distinct sufficiently large primes $p$ and $q$. The following proposition, which we will prove in Section~\ref{sec-diagonal-image}, essentially shows \ref{idea-2}.

\begin{proposition} \label{diag-image}
	For every $d \in \N$ there are integers $P_d$ and $K_d$ with the following property: for every nonzero multilinear polynomial $f$ of degree $d$ with $f_d \neq 0$, there is a set $\mathcal{S}$ of at most $K_d$ primes such that for every prime $p \geq P_d$ with $p \notin \mathcal{S}$ there are matrices $X_1,\ldots,X_d\in M_{p^2}(\C)$ such that 
	\[f_d(X_1,\ldots,X_{d-1}) \in \mathrm{GL}_{p^2}(\C)\]
	and the map
	\[Y \mapsto f(X_1, \ldots, X_{d-1}, X_d Y)\]
	restricts to a linear automorphism of:
	\begin{enumerate}[label=(\roman*)]
		
		\item \label{all-diag} the space of all diagonal matrices, if $f$ is not a sum of commutators;
		\item \label{trace-zero-diag} the space of trace zero diagonal matrices, otherwise.
	\end{enumerate}
\end{proposition}

Using these two propositions we will now prove the main theorem.

\begin{proof}[Proof of Theorem \ref{main-thm}]
	Let $d \in \N$, and take integers $P_d$ and $K_d$ from Proposition \ref{diag-image}. Define
	\[N_d = \left( 2^{K_d+2} P_d \right)^4 .\]
	Let $f$ be a nonzero multilinear polynomial of degree $d$. After relabelling the variables if necessary, we may assume that $f_d\neq0$. Let $n \geq N_d$, and take a matrix $A \in M_n(\C)$ (with $\tr A = 0$ if $f$ is a sum of commutators); we want to show that $A$ is in the image of $f$ in $M_n(\C)$.
	
	Let $p$ and $q$ be two different primes with $P_d \leq p, q \leq 2^{K_d+2} P_d$, which are not contained in the set $\mathcal{S}$, given in Proposition \ref{diag-image} (since the size of $\mathcal{S}$ is at most $K_d$, such two primes exist by Bertrand’s postulate). Since
	\[ n \geq N_d \geq p^2 q^2,\]
	by Proposition \ref{sim-prop} (applied to $a = p^2$ and $b=q^2$), the matrix $A$ is similar to a block matrix $B=(B_{ij})$ for blocks $B_{ij}$ of sizes $n_i \times n_j$ with $n_k \in \{p^2,q^2\}$ for every $k$, and with $B_{ii}$ diagonal for every $i$ (with $\tr B_{ii} = 0$ if $f$ is a sum of commutators).
	Applying Proposition \ref{diag-image} to each diagonal block, we obtain matrices $X_{ij} \in M_{n_i}(\C)$ and a diagonal matrix $Y_i \in M_{n_i}(\C)$ such that
	\[ B_{ii} = f(X_{i1},\ldots, X_{id} Y_i) \quad \text{and} \quad  f_d(X_{i1},\ldots,X_{i,d-1}) \in \mathrm{GL}_{n_i}(\C) .\]
	By Proposition \ref{reg-sur-ind}, the matrix $B$ is in the image of $f$ on $M_n(\C)$. Because $A$ is similar to $B$, and the image of any noncommutative polynomial is closed under conjugation with invertible matrices, the matrix $A$ is also contained in the image of $f$. Since $A$ was arbitrary (with $\tr A = 0$ if $f$ is a sum of commutators), this concludes the proof.
\end{proof}

\section{Similarity to matrices with diagonal blocks}\label{sec-similarity}

This section is dedicated to proving Proposition \ref{sim-prop}. We will start by showing a lemma.


\begin{lemma} \label{lemma-gamma}
	Let $n \in \N$ and let $A \in M_n(\C)$ be nonscalar. For every positive integer $m \leq \lfloor n/2 \rfloor$, the matrix $A$ is similar to a block matrix
	\[\begin{pmatrix} B & C \\ D & E \end{pmatrix},\]
	where $B \in M_{m}(\C)$ is diagonal with $\tr B = 0$. If $m = \lfloor n/2 \rfloor$, then $E$ can also be chosen diagonal.
\end{lemma}

\begin{proof}
	Choose a basis $e_1,\ldots, e_n$ of $\C^n$ in which
	\[
	Ae_1=\lambda_1e_1,\qquad
	Ae_j=\lambda_je_j+\mu_{j-1}e_{j-1}\quad(2\leq j\leq n)
	\]
	and $\mu_1 \neq 0$. We can indeed find such a basis: if $A$ is not diagonalizable, put $A$ in Jordan normal form and start with a nontrivial Jordan block; if $A$ is diagonalizable, choose an eigenbasis $v_1,\ldots, v_n$ with $v_1$ and $v_2$ corresponding to distinct eigenvalues (we assume $A$ to be nonscalar),
	 and set $e_2= v_1+v_2$ and $e_i = v_i$ for $i \neq 2$.
	 
	We will find a basis $f_1,\ldots, f_n$ in which $A$ has the desired block form. Let $t \in \C$ and set
	\[f_i = e_{2i} \quad (1 \leq i \leq m) \qquad f_{m+1}= e_1 + te_2,\]
	and let $f_i$ for $i > m+1$ be the remaining vectors in
	\[\{e_j:3\leq j\leq n\}\setminus\{e_{2j}:2\leq j\leq m\},\]
	listed in increasing order.
	We have
	\begin{align*}
		Af_1
		&=(\lambda_2-\mu_1t)f_1+\mu_1f_{m+1},\\
		Af_i
		&=\lambda_{2i}f_i+\mu_{2i-1}f_{m+i}
		\qquad (2\leq i\leq m).
	\end{align*}
	Thus the upper-left $m\times m$ block $B$ is diagonal. Choosing
	\[ t=\sum_{i=1}^m \frac{\lambda_{2i}}{\mu_1}\]
	gives $\tr B=0$.
	
	Now assume that $m = \lfloor n/2 \rfloor$. We have
	\begin{align*}
	Af_{m+1} &=(\lambda_1+\mu_1t)f_{m+1}
	+t(\lambda_2-\lambda_1-\mu_1t)f_1 ,\\
	Af_{m+j}
	&=\lambda_{2j-1}f_{m+j}+\mu_{2j-2}f_{j-1}
	\qquad (2\leq j\leq n-m).
	\end{align*}
	Since $j-1\leq n-m-1\leq m$, the lower-right $(n-m)\times(n-m)$ block is also diagonal.
\end{proof}

\begin{proof}[Proof of Proposition \ref{sim-prop}]
	It suffices to show the trace zero assertion (for a matrix $A$ that is not trace zero, apply the proposition to $A - \frac{\tr A}{n} I_n$ and then add the scalar multiple of the identity).
	Without loss of generality assume that $2 \leq a < b$. Since $n \geq ab$, we can write it in the form
	\begin{align} \label{sum-a-b}
		n = ax + by
	\end{align}
	for some $x, y \in \Z_{\geq 0}$; in fact, we can choose $y < a$, and then it follows that $x \geq 2$, since
	$$ ax \mathrel{=} n - by \geq ab - b(a-1) = b.$$
	Consider the set
	\[ \mathcal{T}= \{(z,w) \in \Z_{\geq 2} \times \Z_{\geq 0} \mid w=0 \,\, \text{or} \,\, az \geq b\}.\]
	We showed that $n$ can be written in the form \eqref{sum-a-b} for $(x,y) \in \mathcal{T}$.

	We claim that for every $(z,w ) \in \mathcal{T}$ any matrix $A \in M_{az+bw}(\C)$ with $\tr A = 0$
	is similar to a block matrix $B = (B_{ij})$ where $B_{ij}$ are matrices of sizes $n_i \times n_j$ with $n_k \in \{a,b\}$ for every $k$, and $B_{ii}$ are diagonal matrices with $\tr B_{ii} = 0$.
	
	We proceed by induction on $z+w$. If $z+w =2$, then $z=2$ and $w=0$, and this is precisely the statement of Lemma \ref{lemma-gamma} for $m = a$ (note that $m = \lfloor (az+bw)/2 \rfloor$).
	
	Now assume that $z+w>2$ and that the claim holds for all smaller $z+w$. Set
	\[m = \begin{cases} b ,& \text{if $w \geq 1$,} \\ a, & \text{otherwise.} \end{cases}\]
	Since $(z,w)\in \mathcal{T}$, we have $2m\leq az+bw$, so Lemma \ref{lemma-gamma} applies. This shows that $A$ is similar to a block matrix
	\[\begin{pmatrix} B & C \\ D & E \end{pmatrix},\]
	where $B \in M_m(\C)$ is diagonal with $\tr B =0$. The matrix $E$ also has trace zero and has size $az' + bw'$ for
	\[
	(z',w')=\begin{cases}(z,w-1),&w\geq1,\\(z-1,0),&\text{otherwise}.\end{cases}
	\]
	Clearly $(z',w') \in \mathcal{T}$ and $z'+w' < z+w$, so we may apply the induction hypothesis to show that $E$ is similar to a block matrix whose diagonal blocks are diagonal, trace zero, and of size $a$ or $b$. Changing basis only within the block $E$ preserves $B$, so the same property holds for $A$. This concludes the induction step.
\end{proof}

\section{Independence of roots of unity}

It is no surprise that roots of unity play an important role in our proof, since we will use Weyl matrices (see Section~\ref{sec-diagonal-image}), one of which is a diagonal matrix whose entries are roots of unity.
This section is dedicated to proving the following technical lemma. 

\begin{lemma} \label{root-unity-indep}
	For every $s \in \N$ there is an integer $L_s$ such that for any $c_1, \ldots, c_s \in \C$, not all zero, all but at most $L_s$ primes $p$ satisfy 
	\begin{equation} \label{eq-indep} c_1 \zeta_1 + \cdots + c_s \zeta_s \neq 0\end{equation}
	whenever $\zeta_i$ are pairwise distinct roots of unity of $p$-power order.
\end{lemma}

\begin{proof}
	Take $L_s = (s!)^6$, and without loss of generality assume that all $c_i$ are nonzero (otherwise start with smaller $s$). Evertse's lemma on linear equations in roots of unity \cite[Lemma~3]{Evertse} states that there is a set $U\subseteq \C$ of cardinality at most $L_s$ such that if
	$$ c_1 \zeta_1 + \cdots + c_s \zeta_s = 0$$
	for some roots of unity $\zeta_i$, there are distinct $i$ and $j$ for which
	$$\zeta_i/\zeta_j \in U.$$
	Let $\mathcal{S}$ be the set of all primes $p$ for which some element of $U$ has order $p^r$ with $r \geq 1$. Clearly, the cardinality of $\mathcal{S}$ is at most $L_s$. If we take a prime $p \not\in \mathcal{S}$, then
	$$ c_1 \zeta_1 + \cdots + c_s \zeta_s \neq 0$$
	for any pairwise distinct $p$-power roots of unity $\zeta_i$. Indeed, if this were not the case, then there would be distinct $i$ and $j$ with $\zeta_i/\zeta_j \in U$, but $\zeta_i/\zeta_j$ is an element of order $p^r$ with $r \geq 1$, which is impossible since $p \not\in \mathcal{S}$.
\end{proof}

\section{Diagonal matrices in the image}\label{sec-diagonal-image}
	
The goal of this section is to prove Proposition \ref{diag-image}. We will use Weyl matrices, defined in the next paragraph, which Dykema and Klep already used in this setting \cite{DK}.
	
Let $n\geq2$ and take a primitive $n$-th root of unity $\zeta$, i.e., $\zeta^n=1$ and $\zeta^m \neq 1$ for any $m = 1, 2, \ldots, n-1$.
Define matrices
\[ 
P=
\begin{pmatrix}
	0 & 0 & \cdots & 0 & 1\\
	1 & 0 & \cdots & 0 & 0\\
	0 & 1 & \ddots & \vdots & \vdots\\
	\vdots & \ddots & \ddots & 0 & 0\\
	0 & \cdots & 0 & 1 & 0
\end{pmatrix},
\qquad
Q=
\begin{pmatrix}
	1 & 0 & \cdots & 0\\
	0 & \zeta & \ddots & \vdots\\
	\vdots & \ddots & \ddots & 0\\
	0 & \cdots & 0 & \zeta^{n-1}
\end{pmatrix}.
\]
The matrices $P$ and $Q$ are unitary and satisfy $QP=\zeta PQ$, and the set $\{ P^i Q^j \}_{0 \leq i,j < n}$ forms a basis of $M_n(\C)$.

We will choose each matrix $X_i$ for $i <d$ in Proposition \ref{diag-image} to be of the form $P^{s_i} Q$ for some $s_i$, and $X_d = P^{-\sum_{i=1}^{d-1}s_i}Q^{1-d}$.
For integers $s_1,\ldots,s_{d-1},a,b$, set
\[
Z_i=P^{s_i}Q \quad (1\leq i<d),
\qquad
Z_d=P^{-\sum_{i=1}^{d-1}s_i}Q^{1-d}P^aQ^b.
\]
Then, for every $\sigma\in S_d$, we have
\begin{equation}\label{eq-Z} \begin{aligned}
	&Z_{\sigma(1)}\cdots Z_{\sigma(d)}
	=\zeta^{e_\sigma}P^aQ^b,
	\quad\text{where}\\
	e_\sigma
	&=\sum_{i=1}^{d-1}
	\bigl(\sigma^{-1}(i)-\sigma^{-1}(d)\bigr)s_i
	+\sum_{\substack{1\leq i<d\\
			\sigma^{-1}(i)>\sigma^{-1}(d)}}
	\bigl((b-d)s_i-a\bigr).
	\end{aligned}
\end{equation}

Before proving Proposition \ref{diag-image}, let us establish the following technical lemma.

\begin{lemma}\label{lemma-f}
	Let $d, m \in \N$ and $d \leq m$. For $\sigma\in S_d$ and $1\leq i\leq d$, set
	\[ h_{\sigma,m}(i) = \sigma^{-1}(i)-\sigma^{-1}(d) -m \, \mathbf{1}_{\{\sigma^{-1}(i)>\sigma^{-1}(d)\}}.\]
	If $\sigma, \rho \in S_d$ satisfy
	\begin{equation}\label{eq-lemma-f} h_{\sigma,m}(i)= h_{\rho,m}(i) \quad \text{for every $i=1,\ldots, d$,}\end{equation}
	then $\rho = \sigma \circ (1 \, \cdots \, d)^r$ for some integer $r$. Moreover, if $m > d$, then $\rho = \sigma$.
\end{lemma}

\begin{proof}
	First assume that $m=d$, and set $r = \sigma^{-1}(d) - \rho^{-1}(d)$. Equalities \eqref{eq-lemma-f} show that
	\[\rho^{-1}(i) \equiv \sigma^{-1}(i) - r \pmod{d}.\]
	Putting $i = \rho(j)$ yields
	\[ (\sigma^{-1} \circ \rho)(j) \equiv j+r \pmod{d},\]
	and hence $ \rho = \sigma \circ (1\, \cdots \, d)^r$.
	
	Now assume that $m >d$. Since
	$$ \sum_{i=1}^d h_{\sigma, m}(i) = \dfrac{d(d+1)}{2}-d \sigma^{-1}(d)-m(d-\sigma^{-1}(d)),$$
	summing the equalities \eqref{eq-lemma-f} yields
	$$ \sigma^{-1}(d) = \rho^{-1}(d).$$
	Each equality \eqref{eq-lemma-f} then shows
	\[\rho^{-1}(i) \equiv \sigma^{-1}(i) \pmod{m}.\]
	Both sides lie in $\{1,\ldots,d\}$ and $m>d$, so $\sigma=\rho$.
\end{proof}

We are now in a position to prove Proposition \ref{diag-image}.

\begin{proof}[Proof of Proposition \ref{diag-image}]
	Set
	\begin{equation} \label{eq-t} t_i = (2d)^{i-1} \,\, \text{for $1 \leq i < d$}\quad \text{and} \quad P_d = 1 +2d \sum_{i=1}^{d-1} t_i.\end{equation}
	Note that for every prime $p \geq P_d $ and any $a_i, b_i \in \{ -2d, -2d+1, \ldots , -1 \}$, we have
	\begin{align} \label{eq-t-sum} \sum_{i=1}^{d-1} a_i t_i \equiv \sum_{i=1}^{d-1} b_i t_i  \,\,\, ({ \rm mod} \,\, p) \implies a_i = b_i \,\, \text{for every $i$}.\end{align}
	This is the only property of $t_i$ and $P_d$ that we need.
	
	Let $\mathcal{P}_f$ be the set of partitions of nonempty subsets of $S_d$ into nonempty blocks $C_1,\ldots,C_s$ for which not all the sums
	$$ c_i = \sum_{\sigma \in C_i} \lambda_{\sigma}$$
	are zero. For each partition $C=(C_1,\ldots,C_s)\in\mathcal{P}_f$,
	let $\mathcal{S}_C$ be the set of all primes $p$ for which there
	exist pairwise distinct roots of unity $\xi_1,\ldots,\xi_s$,
	each of $p$-power order, such that
	\[
	\sum_{j=1}^{s} c_j\xi_j=0.
	\]
	By Lemma \ref{root-unity-indep}, we have $|\mathcal{S}_C|\leq L_s$. Define
	\[\mathcal{S}=\bigcup_{C\in\mathcal{P}_f}\mathcal{S}_C.\]
	Since $S_d$ has $2^{d!}$ subsets, and each subset of size $m$ has at most $m^m \leq (d!)^{d!}$ partitions, the set $\mathcal{S}$ has cardinality at most
	\[ K_d = 2^{d!} (d!)^{d!} \max_{1 \leq s \leq d!} L_s.\]
	By construction, for any subset $I \subseteq S_{d}$, any prime $p \not\in \mathcal{S}$, and any roots of unity $\zeta_{\sigma} \in \C$ of $p$-power order, we have
	\begin{equation} \label{eq-zeta} \sum_{\sigma\in I}\lambda_\sigma\zeta_\sigma=0 \quad\Longrightarrow\quad \sum_{\substack{\sigma\in I \\ \zeta_\sigma=\eta}}\lambda_\sigma=0 \quad\text{for every occurring root }\eta. \end{equation}
	Let $p$ be a prime with $p \geq P_d$ and $p \notin \mathcal{S}$, and set $n=p^2$. 
	
	\emph{Case \ref{all-diag}:} Assume that $f$ is not a sum of commutators. Set
	\[X_i = P^{t_i} Q \,\, \text{for $1 \leq i < d$} \,\,  \text{and} \,\,  X_d = P^{-\sum_{i=1}^{d-1} t_i} Q^{1-d}.\]
	Consider the matrices
	$$ Y_{a,b} = P^{ap} Q^{bp} \quad \text{for $0 \leq a,b < p$.}$$
	The matrices $Y_{a,b}$ commute among themselves and are unitary, and since they clearly span a space of dimension $p^2 = n$, their span is unitarily conjugate to the space of all diagonal matrices.

	Formula \eqref{eq-Z} with $s_i=t_i$ and with $a,b$ replaced by $ap,bp$ gives us
	\begin{equation} \label{eq-e} \begin{aligned}&f(X_1,\ldots,X_{d-1},X_d Y_{a,b}) = \Big( \sum_{\sigma \in S_d} \lambda_{\sigma} \zeta^{e_{\sigma,a,b}} \Big) Y_{a,b}, \,\, \text{where} \\
		e_{\sigma,a,b} = &\sum_{i=1}^{d-1} \bigl(\sigma^{-1}(i)-\sigma^{-1}(d)\bigr)t_i + \sum_{\substack{1\leq i<d\\ \sigma^{-1}(i)>\sigma^{-1}(d)}} ((bp-d) t_i-ap). \end{aligned}\end{equation}
	Note that
	\[ e_{\sigma,a,b} \equiv \sum_{i=1}^{d-1} h_{\sigma,d}(i) t_i  \pmod{p},\]
	for $h_{\sigma,d}(i)$ defined in Lemma \ref{lemma-f}.
	By \eqref{eq-t-sum} and Lemma \ref{lemma-f} with $m=d$, we have
		\begin{equation} \label{eq-e-implies} e_{\sigma,a,b}  \equiv e_{\rho,a,b} \pmod{p} \implies \text{$\rho = \sigma \circ (1\,\cdots\,d)^r$ for some integer $r$}.
	\end{equation}
	In particular, implication \eqref{eq-e-implies} shows that if $\sigma(d)  = \rho(d) = d$ and $\sigma \neq \rho$, then $\zeta^{e_{\sigma,0,0}} \neq \zeta^{e_{\rho,0,0}}$, and therefore by \eqref{eq-zeta}, the following matrix
	\[ f_d(X_1,\ldots,X_{d-1})X_d  = \big( \sum_{\substack{\sigma\in S_d \\ \sigma(d) = d}}\lambda_\sigma \zeta^{e_{\sigma,0,0}} \big) I_{n}\]
	is nonzero; hence
	\[f_d(X_1,\ldots,X_{d-1}) \in \mathrm{GL}_n(\C).\]
	
	Fix $0\leq a,b<p$. For a contradiction, suppose that
    \[\sum_{\sigma\in S_d}\lambda_\sigma\zeta^{e_{\sigma,a,b}}=0.\]
    By implication \eqref{eq-zeta}, we have
	\[ \sum_{\substack{\sigma\in S_d \\ e_{\sigma,a,b}\equiv e \pmod{n}}}\lambda_\sigma=0\]
	for every $e \in \{0,1, \ldots, n-1\}$.
	Fix $\sigma\in S_d$ and sum the equations corresponding to the distinct residues of $e_{\sigma\circ(1\,\cdots\,d)^r,a,b}$, for $1\leq r\leq d$. By \eqref{eq-e-implies}, the permutations occurring in these equations are precisely the cyclic rotations of $\sigma$. Thus
	
	$$ \sum_{i=1}^d \lambda_{\sigma \circ (1\, \cdots \, d)^i} = 0.$$
	Since $\sigma$ was arbitrary, this shows that $f$ is a sum of commutators, a contradiction. Therefore
    
    \begin{equation}\label{eq-nonzero-diagonal}
    \sum_{\sigma\in S_d}\lambda_\sigma\zeta^{e_{\sigma,a,b}}\neq0
    \qquad(0\leq a,b<p).
    \end{equation}
    
    Choose a unitary matrix $U$ such that $U^*\operatorname{span}\{Y_{a,b}\}U$ is the diagonal algebra, and replace every $X_i$ by $U^*X_iU$. By \eqref{eq-e} and \eqref{eq-nonzero-diagonal}, the map
    \[Y\mapsto f(X_1,\ldots,X_{d-1},X_dY)\]
    then restricts to a linear automorphism of the diagonal algebra, and $f_d(X_1,\ldots,X_{d-1})$ remains invertible. This concludes case \ref{all-diag}.

	 \emph{Case \ref{trace-zero-diag}:} Assume that $f$ is a sum of commutators. Since $f_d \neq 0$, we may relabel $x_1,\ldots,x_{d-1}$ so that $\lambda_{\mathrm{id}} \neq 0$. Set
	 $$X_1 = PQ, \,\, X_i = P^{pt_{i-1}} Q \,\, \text{for $2 \leq i < d$,} \,\,  \text{and} \,\,  X_d = P^{-1-p\sum_{i=1}^{d-2} t_i} Q^{1-d}.$$
	 For $k=0,\ldots,n-1$, formula \eqref{eq-Z} with $a=0$ and $b=k$ gives us
	 \begin{equation} \label{eq-e-ii} \begin{aligned} f(X_1,&\ldots,X_{d-1},X_d Q^k) = \Big( \sum_{\sigma \in S_d} \lambda_{\sigma} \zeta^{e_{\sigma,k}} \Big) Q^k, \,\, \text{where} \\
	 		e_{\sigma,k} ={}&\sigma^{-1}(1)-\sigma^{-1}(d) + (k-d) \mathbf{1}_{\{\sigma^{-1}(1)>\sigma^{-1}(d)\}} \\
	 		+&p \sum_{i=2}^{d-1}  \left( \bigl(\sigma^{-1}(i)-\sigma^{-1}(d)\bigr) +(k-d)\mathbf{1}_{\{\sigma^{-1}(i)>\sigma^{-1}(d)\}} \right) t_{i-1}.
	  \end{aligned} \end{equation}
	  Note that
	  \begin{align*} e_{\sigma, 0} &= h_{\sigma,d}(1) + p \sum_{i=2}^{d-1} h_{\sigma,d}(i) t_{i-1} \quad \text{and} \\
	  e_{\sigma, k} &= e_{\sigma,0} +k\left(
	  	\mathbf 1_{\{\sigma^{-1}(1)>\sigma^{-1}(d)\}}
	  	+p\sum_{\substack{2\le i<d\\
	  			\sigma^{-1}(i)>\sigma^{-1}(d)}}t_{i-1} \right)
	  \end{align*}
	  for $h_{\sigma,d}(i)$ defined in Lemma \ref{lemma-f}. By a short computation modulo $p$ and application of equality \eqref{eq-t} and Lemma \ref{lemma-f}, we obtain
	  \begin{align} \label{eq-e-implies-ii} e_{\sigma,0} \equiv e_{\rho,0} \,\, ({\rm mod} \, n) \implies \rho = \sigma \circ (1 \, \cdots\, d)^{r} \,\, \text{for some integer $r$}.\end{align}
	  In particular, implication \eqref{eq-e-implies-ii} shows that if $\sigma(d)  = \rho(d) = d$ and $\sigma \neq \rho$, then $\zeta^{e_{\sigma,0}} \neq \zeta^{e_{\rho,0}}$, and therefore by \eqref{eq-zeta}, the following matrix
	  \[ f_d(X_1,\ldots,X_{d-1})X_d = \big( \sum_{\substack{\sigma\in S_d \\ \sigma(d) = d}}\lambda_\sigma \zeta^{e_{\sigma,0}} \big) I_n\]
	  is nonzero; hence
	  \[f_d(X_1,\ldots,X_{d-1}) \in \mathrm{GL}_n(\C).\]
	  
	 Since the matrices $Q^k$ for $k=1,\ldots,n-1$ span the space of all trace zero diagonal matrices, it suffices to show that
	 \[\sum_{\sigma \in S_d} \lambda_{\sigma} \zeta^{e_{\sigma,k}} \neq 0\]
	 for every $k=1,\ldots,n-1$. From now on let $k$ be fixed.

	 If $p\mid k$, note that
	 \[ e_{\sigma,k} \equiv e_{\sigma,0} + k  \mathbf{1}_{\{\sigma^{-1}(1)>\sigma^{-1}(d)\}} \pmod{n},\]
	 and therefore
	 \begin{align*}
	 	\sum_{\sigma\in S_d}\lambda_\sigma\zeta^{e_{\sigma,k}}
	 	&=
	 	\sum_{\substack{\sigma\in S_d\\
	 			\sigma^{-1}(1)<\sigma^{-1}(d)}}
	 	\lambda_\sigma\zeta^{e_{\sigma,0}}
	 	+\zeta^k
	 	\sum_{\substack{\sigma\in S_d\\
	 			\sigma^{-1}(1)>\sigma^{-1}(d)}}
	 	\lambda_\sigma\zeta^{e_{\sigma,0}}\\
	 	&=(1-\zeta^k)
	 	\sum_{\substack{\sigma\in S_d\\
	 			\sigma^{-1}(1)<\sigma^{-1}(d)}}
	 	\lambda_\sigma\zeta^{e_{\sigma,0}}.
	 \end{align*}
	 This scalar is nonzero by Lemma \ref{root-unity-indep} and implication \eqref{eq-e-implies-ii}. This settles the case $p\mid k$; suppose now that $p\nmid k$.
	 
	 For a contradiction, suppose
	 \[ \sum_{\sigma\in S_d}\lambda_\sigma\zeta^{e_{\sigma,k}} = 0.\]
	 By implication \eqref{eq-zeta}, we have
	 \begin{equation}\label{eq-sum} \sum_{\substack{\sigma\in S_d \\ e_{\sigma,k}\equiv e \pmod{n}}}\lambda_\sigma=0\end{equation}
	 for every $e \in \{0,1, \ldots, n-1\}$.
	 Since by assumption $\lambda_{\mathrm{id}} \neq 0$, there is a permutation $\tau \in S_d$, $\tau \neq \mathrm{id}$, with
	 \begin{equation} \label{eq-tau} e_{\tau,k} \equiv e_{\mathrm{id},k} \pmod{n}.\end{equation}
	 We have $e_{\mathrm{id},k} \equiv 1-d$ modulo $p$.
	 
	 Suppose that $\tau^{-1}(1) < \tau^{-1}(d)$. Considering \eqref{eq-tau} modulo $p$, we obtain
	 \[ \tau^{-1}(1) - \tau^{-1}(d) \equiv 1-d \pmod{p}.\]
	 Since both sides lie in $\{-d+1,\ldots,-1\}$ and $p \geq d$, we have
	 \[\tau^{-1}(1) - \tau^{-1}(d) = 1-d .\]
	 This is only possible if $\tau(1) = 1$ and $\tau(d)=d$. Equality \eqref{eq-e-ii} then yields
	 \[ e_{\tau,k} = 1-d + p \sum_{i=2}^{d-1}(\tau^{-1}(i)-d) t_{i-1}.\]
Subtracting $1-d$ from both sides of \eqref{eq-tau}, dividing
by $p$, and applying \eqref{eq-t-sum} gives
\[
\tau^{-1}(i)-d=i-d\qquad(2\leq i<d).
\]
Together with $\tau(1)=1$ and $\tau(d)=d$, this shows that
$\tau=\mathrm{id}$, a contradiction.
	 
	 Therefore $\tau^{-1}(1) > \tau^{-1}(d)$, and we have
	 $$k \equiv -k'  \quad ({\rm mod} \,\, p) \quad \text{for} \,\, k' = - 1+\tau^{-1}(1)-\tau^{-1}(d).$$
	 Since $p\nmid k$, we have $k'\neq0$, and hence $1\leq k'\leq d-2$. For $d=2$ this is already a contradiction. For $d\geq3$, we can write
	 \[
	 \begin{aligned}
	 	e_{\sigma,k}\equiv{}
	 	h_{\sigma,d}(1)
	 	+k\mathbf{1}_{\{\sigma^{-1}(1)>\sigma^{-1}(d)\}}
	 	+p\sum_{i=2}^{d-1}
	 	h_{\sigma,d+k'}(i) t_{i-1}
	 	\pmod{n}.
	 \end{aligned}
	 \]

	 Since $f$ is a sum of commutators, there is a permutation $\sigma = (1 \, \cdots \, d)^r$ for some $r \in \{1,\ldots, d-1\}$ such that $\lambda_\sigma \neq 0$. By equality \eqref{eq-sum}, there is a permutation $\rho \in S_d$, $\rho \neq \sigma$,	 with
	 \begin{equation} \label{eq-rho} e_{\rho,k} \equiv e_{\sigma,k} \pmod{n}.\end{equation}
	 
	 Suppose $\rho^{-1}(1) < \rho^{-1}(d)$. Since $\sigma = (1 \, \cdots \, d)^r$ and $\sigma \neq \mathrm{id}$, we have
	 \[\sigma^{-1}(1)-\sigma^{-1}(d)=1,\]
	 and therefore
	 \[e_{\sigma,k} \equiv 1-d+k \pmod{p}.\]
	 Considering \eqref{eq-rho} modulo $p$ and using $k \equiv -k' \pmod{p}$, we obtain
	 \[\rho^{-1}(1)-\rho^{-1}(d)\equiv1-d-k'\pmod{p}.\]
	 Since both sides lie in $\{-2d,-2d+1,\ldots,-1\}$ and $p \geq 2d$, we have
	 \[\rho^{-1}(1)- \rho^{-1}(d)=1-d-k'.\]
	 But $\rho^{-1}(1)- \rho^{-1}(d)$ can never be strictly less than $1-d$ -- a contradiction.
	 
	 Therefore $\rho^{-1}(1) > \rho^{-1}(d)$. Considering \eqref{eq-rho} modulo $p$ yields
	 \[\rho^{-1}(1) = \rho^{-1}(d) + 1,\]
	 and in particular,
	 \[h_{\rho,d+k'}(1) = h_{\sigma,d+k'}(1).\]
The terms $h_{\rho,d}(1)+k$ and $h_{\sigma,d}(1)+k$ are both
$1-d+k$. Subtracting them in \eqref{eq-rho} and dividing by $p$
therefore gives
\[
\sum_{i=2}^{d-1}h_{\rho,d+k'}(i)t_{i-1}
\equiv
\sum_{i=2}^{d-1}h_{\sigma,d+k'}(i)t_{i-1}\pmod{p}.
\]
For $2\leq i<d$, both $h_{\rho,d+k'}(i)$ and
$h_{\sigma,d+k'}(i)$ lie in $\{-2d,-2d+1,\ldots,-1\}$.
Thus \eqref{eq-t-sum} gives
\[
h_{\rho,d+k'}(i)=h_{\sigma,d+k'}(i)\qquad(2\leq i<d).
\]
We already have equality for $i=1$, and both values are zero for
$i=d$. Applying Lemma \ref{lemma-f} with $m=d+k'>d$ now gives
$\rho=\sigma$, a contradiction.
\end{proof}

%

{
\section*{Funding}
The author was supported by the Slovenian Research and Innovation Agency (ARIS) project J1-60025.
}

{
\section*{AI disclosure}
The main proof idea was developed with the help of ChatGPT. The manuscript was written entirely by the author, who takes responsibility for its mathematical content.
}


\begin{thebibliography}{FdMdSdS22}

\bibitem[BK09]{BK09}
M.~Bre{\v{s}}ar and I.~Klep.
\newblock Values of noncommutative polynomials, {Lie} skew-ideals and tracial
  {Nullstellens{\"a}tze}.
\newblock {\em Mathematical Research Letters}, 16(4):605--626, 2009.

\bibitem[BM26]{BM26}
M.~Bre{\v{s}}ar and C.~Mart{\'i}nez.
\newblock {Waring} problems across algebra, 2026.
\newblock Preprint, arXiv:2603.07033.

\bibitem[DK16]{DK}
K.~J. Dykema and I.~Klep.
\newblock Instances of the {Kaplansky--Lvov} multilinear conjecture for
  polynomials of degree three.
\newblock {\em Linear Algebra and its Applications}, 508:272--288, 2016.

\bibitem[Eve99]{Evertse}
J.-H. Evertse.
\newblock The number of solutions of linear equations in roots of unity.
\newblock {\em Acta Arithmetica}, 89(1):45--51, 1999.

\bibitem[FdMdSdS22]{FMS22}
P.~S. Fagundes, T.~C. de~Mello, and P.~H. da~Silva~dos Santos.
\newblock On the {Mesyan} conjecture.
\newblock {\em Turkish Journal of Mathematics}, 46(5):1794--1808, 2022.

\bibitem[FKS93]{Dniester}
V.~T. Filippov, V.~K. Kharchenko, and I.~P. Shestakov, editors.
\newblock {\em The {Dniester} Notebook: Unsolved Problems in the Theory of
  Rings and Modules}.
\newblock Mathematics Institute, Siberian Branch, Russian Academy of Sciences,
  Novosibirsk, fourth edition, 1993.

\bibitem[KBMR12]{KMR2}
A.~Kanel-Belov, S.~Malev, and L.~Rowen.
\newblock The images of non-commutative polynomials evaluated on {$2\times2$}
  matrices.
\newblock {\em Proceedings of the American Mathematical Society},
  140(2):465--478, 2012.

\bibitem[KBMR16]{KMR3}
A.~Kanel-Belov, S.~Malev, and L.~Rowen.
\newblock The images of multilinear polynomials evaluated on {$3\times3$}
  matrices.
\newblock {\em Proceedings of the American Mathematical Society}, 144(1):7--19,
  2016.

\bibitem[KBMRY20]{KMRY}
A.~Kanel-Belov, S.~Malev, L.~Rowen, and R.~Yavich.
\newblock Evaluations of noncommutative polynomials on algebras: methods and
  problems, and the {L'vov--Kaplansky} conjecture.
\newblock {\em SIGMA. Symmetry, Integrability and Geometry: Methods and
  Applications}, 16:071, 2020.
\newblock 61 pages.

\bibitem[Vit26]{Vitas3}
D.~Vitas.
\newblock The {L'vov--Kaplansky} conjecture for polynomials of degree three.
\newblock {\em Linear Algebra and its Applications}, 733:205--232, 2026.

\end{thebibliography}
\end{document}